\documentclass[11pt,letterpaper]{article}
\usepackage[letterpaper,margin=28mm]{geometry}
\usepackage{tikz}
\usepackage{placeins}
 \usetikzlibrary{arrows.meta,positioning}
\usepackage{authblk}
\usepackage[T1]{fontenc}
\usepackage[utf8]{inputenc}
\usepackage{lmodern}
\usepackage{amsmath,amssymb,amsthm,mathtools}
\usepackage{microtype}
\usepackage{xcolor}
\usepackage[colorlinks=true,linkcolor=blue!40!black,citecolor=blue!40!black,urlcolor=blue!40!black]{hyperref}
\newtheorem{theorem}{Theorem}[section]
\newtheorem{lemma}[theorem]{Lemma}
\newtheorem{proposition}[theorem]{Proposition}
\newtheorem{corollary}[theorem]{Corollary}
\theoremstyle{definition}
\newtheorem{definition}[theorem]{Definition}

\theoremstyle{remark}
\newtheorem{remark}[theorem]{Remark}
\newcommand{\E}{\operatorname{E}}
\newcommand{\Perm}{\operatorname{Perm}}
\newcommand{\cpx}{\operatorname{cpx}}
\newcommand{\LL}{\mathcal L}
\newcommand{\II}{\mathrm{II}}
\title{Critical Dependencies and an Unbounded Improvement of the Essential-Dependency Lower Bound for Krohn--Rhodes Complexity}
\author[]{Hanna Derets}
\author[]{Chrystopher L. Nehaniv}
\affil[]{University of Waterloo\\ Waterloo, Ontario, Canada}
\date{}
\begin{document}
\maketitle
\begin{abstract}
Rhodes' essential-dependency lower bound for Krohn--Rhodes complexity
(J.~Rhodes, \emph{Applications of Automata Theory and Algebra},
written in 1971; World Scientific, 2010, Theorem~4.11a)
exploits chains of nontrivial subgroups of a finite transformation
semigroup with strictly decreasing identity idempotents and images.
Rhodes' 1971 text indicates how this bound could be proved,
without supplying the details.
We introduce \emph{critical dependencies}, weakening the
essential-dependency condition: the subgroup of the next group
realized by idempotent-translator words need only have normal closure in that group equal to the whole group, rather than equal the group itself.
Using the Rhodes--Tilson Type I/Type II alternating-chain lower bound
(J.~Rhodes and B.~R.~Tilson,
\emph{Journal of Pure and Applied Algebra}
\textbf{2} (1972), 13--71),
we prove that a chain of $m$ nontrivial subgroup levels
linked by critical dependencies yields complexity at least $m$.
This strengthens Rhodes' result and gives a new proof of his
lower bound.
Moreover, we construct a family of transformation monoids, the
\emph{burning tower of triangles monoids}, for which the
critical-dependency lower bound is exact and arbitrarily large,
whereas the essential-dependency lower bound is exactly two.
Thus the difference between the two bounds is unbounded.
We further show that essential dependencies necessarily have strictly
decreasing supports, whereas in a critical dependency the lower group
may move points fixed by the upper group and may even have support of
greater cardinality.
\end{abstract}

\noindent\textbf{Keywords:} Krohn--Rhodes complexity, finite transformation
semigroups, essential dependencies, critical dependencies, normal closure.

\noindent\textbf{2020 Mathematics Subject Classification:} Primary 20M35; secondary 20M20.

\section*{Introduction}
Rhodes stated the essential-dependency lower bound for Krohn--Rhodes complexity in
Theorem~4.11a of~\cite{WildBook}, and the book indicates a method of
proving it, but gives no detailed proof.\footnote{Rhodes \cite[pp.~32, 50]{WildBook} indicated that the essential-dependency lower bound could be
proved using his Corollary~3.35, which makes a function on finite semigroups a
lower bound for complexity if (1) it does not increase under surjective morphisms
and (2) is bounded above by the complexity upper bound defined by   alternating
$\gamma$- and $L'$-surmorphisms (Definition~3.23 and formula~3.27).
He also asserts that the maximum length of an essential-dependency chain
is at most the lower bound of Rhodes and Tilson~\cite{RT1971},
 and suggests strengthening the definition of essential dependency using
the improved lower bounds of~\cite{RT1972} or subsequent work, but does not supply details.}
In the present paper, we give an alternative proof based on the more general
notion of critical dependency, using
the Rhodes--Tilson Type~I/Type~II alternating-chain lower bound~\cite{RT1972}
(see also \cite[Theorem~4.12.17]{RS2009}). Our result includes Rhodes' essential-dependency
lower bound as a special case and establishes a strictly stronger lower bound.
We are interested in efficiently checkable lower bounds.

More general flow-based lower bounds were obtained by Henckell, Rhodes and
Steinberg~\cite{HRS2012}. Building on these methods, Margolis, Rhodes and
Schilling~\cite{MRS2024} have announced the decidability of Krohn--Rhodes
complexity for all finite semigroups and automata; see also their
survey~\cite{MRS2025}. To our knowledge, there are no implementations of the
lower bounds of Henckell, Rhodes and Steinberg, nor of the new methods of
Margolis, Rhodes and Schilling for deciding complexity. We do not claim that the
bound proved here is exact in general or that it improves the more general
flow-based bounds.

Essential-dependency chains have already been used to obtain lower bounds for
Krohn--Rhodes complexity in the study of games~\cite{GaoNehanivEgriNagy2025} and
in the investigation of the evolution of hierarchical complexity in finite
automata~\cite{NehanivDeretsDo2026}. As an application, the critical-dependency
lower bound is used in~\cite{Nehaniv2026}
to show that, for every positive integer $n$, there is a finite transformation
monoid of complexity $2n+1$ with a regular $\mathcal J$-class whose removal
leaves a maximal proper subsemigroup of complexity $n$. The lower bound $2n+1$
comes from a chain of $2n+1$ nontrivial subgroup levels linked by critical
dependencies. These monoids realize the sharpness of Rhodes' bound
$\cpx(S)\leq2\cpx(M)+1$ for a maximal proper subsemigroup $M$ of $S$
\cite[Theorem~3.29a]{WildBook}, giving explicit examples of what Rhodes called
\emph{genius jumps}.

\section{Definitions and main result}
All semigroups and sets here are finite.  Let $(X,S)$ be a faithful right
transformation semigroup, with $x(st)=(xs)t$.  Write
$Xs=\{xs:x\in X\}$, $\E(S)=\{e\in S:e^2=e\}$, and
$H(e)$ for the maximal subgroup of $S$ with identity $e$.
For idempotents $f,e$, write $f\le e$ if $ef=fe=f$.
Faithfulness means that distinct elements of $S$ induce distinct
transformations of $X$. The rank of $s\in S$ is $|Xs|$.
We write $\mathcal T_X$ for the full transformation monoid on $X$,
$\operatorname{Sym}(Y)$ for the group of all permutations of a finite set
$Y$, and $S_n$ for the symmetric group on $n$ letters (thus $S_3$ and $S_4$
are the symmetric groups on three and four letters). Write $C_n$ for a cyclic group of order $n$.
For a set of elements $A$ of a semigroup, $\langle A\rangle$ denotes
the subsemigroup generated by $A$. In the context of finite groups, the
same notation denotes the subgroup generated by $A$ (for nonempty $A$
these agree).

The \emph{Krohn--Rhodes (group) complexity} $\cpx(T)$ of a finite
semigroup $T$ is the least number of nontrivial group factors in an
iterated wreath product of finite groups and finite aperiodic semigroups
of which $T$ is a divisor (i.e., a homomorphic image of a subsemigroup).
A finite semigroup is aperiodic if all its subgroups are trivial.

For a finite semigroup $T$, let $T^1$ denote $T$ with an identity adjoined
if necessary. Green's $\LL$-preorder on $T$ is defined by
$a\le_{\LL}b$ if and only if $T^1a\subseteq T^1b$ (equivalently,
$a=ub$ for some $u\in T^1$). The associated equivalence relation is
$a\mathrel{\LL}b$ if and only if $T^1a=T^1b$.

For an element $g$ of a finite group, $\omega=\omega(g)$ is the least
integer $>1$ for which $g^\omega$ is idempotent. Then $g^\omega$ is the
group identity, and $g^{\omega-1}$ is its inverse. This notation applies
both to subgroups of $S$ and to finite permutation groups. If $g$ is
an element of a subgroup of $S$, then $g^{\omega-1}$ denotes its inverse
in that subgroup of $S$, not merely the inverse of an induced permutation.
For finite groups $K\le G$, define
\begin{equation}\label{eq:conjugates}
 K^G=\{g^{\omega-1}kg:g\in G,\ k\in K\},
 \qquad \langle K^G\rangle=\text{the subgroup generated by }K^G.
\end{equation}
This last subgroup is the \emph{normal closure} of $K$ in $G$.

Let $G_1,\ldots,G_m$ be nontrivial subgroups of $S$ with identities
$e_1,\ldots,e_m$, such that
\begin{equation}\label{eq:chain}
 e_1>e_2>\cdots>e_m, \qquad
 X_1\supsetneq X_2\supsetneq\cdots\supsetneq X_m,
 \qquad X_k=Xe_k\quad(1\le k\le m).
\end{equation}
For a step from $G_k$ to $G_{k+1}$, we refer to these groups
as the upper and lower groups, respectively.

A subset $Z\subseteq X$ is an \emph{image of an idempotent}
if $Z=Xe$ for some $e\in\E(S)$.
For such $Z$, let
$\Perm(Z)=\{s|_Z:s\in S,\ Zs=Z\}$ be the
\emph{permutator group} of $Z$ in $S$.
By Lemma~\ref{lem:local} below, the restriction map
$\rho_e:H(e)\to\Perm(Xe)$, $h\mapsto h|_{Xe}$,
is an isomorphism.
Conversely, for a subgroup $G\leq\Perm(Xe)$, its lift
$\rho_e^{-1}(G)\leq H(e)$ depends on the choice of $e$.
For a step $G_k\to G_{k+1}$ of a chain as in~\eqref{eq:chain},
following Rhodes~\cite[\S4.11, pp.~49--50]{WildBook}, put
\begin{equation}\label{eq:Ij}
\begin{aligned}
 \mathcal O_{k+1}
 &=\{X_{k+1}g:g\in G_k\},\\
 \mathcal I_{k+1}
 &=\{f\in\E(S):Xf=X_kf\in\mathcal O_{k+1}\}.
\end{aligned}
\end{equation}
An \emph{idempotent translator} for this step is an
$f\in\mathcal I_{k+1}$, that is, an idempotent satisfying
$X_{k+1}g=Xf=X_kf$ for some $g\in G_k$.
In particular, $e_{k+1}\in\mathcal I_{k+1}$.

A \emph{translator word} is a nonempty finite sequence of such
idempotents, identified with its product in $S$ when considering
its action.
Each idempotent translator fixes its own image pointwise.
A translator word may move $X_{k+1}$ through other members of
$\mathcal O_{k+1}$ and return it bijectively to $X_{k+1}$,
thereby inducing a permutation.
For a word that does so, each intermediate image belongs to
$\mathcal O_{k+1}$ and has cardinality $|X_{k+1}|$,
since composition cannot increase image cardinality.

The group of \emph{permutations of $X_{k+1}$ induced by
translator words} is
\begin{equation}\label{eq:Pj}
\begin{aligned}
 P_{X_k\supsetneq X_{k+1}}(G_k)
 &=\{w|_{X_{k+1}}:w\in\langle\mathcal I_{k+1}\rangle,\
                 X_{k+1}w=X_{k+1}\}\\
 &\leq\Perm(X_{k+1}).
\end{aligned}
\end{equation}
This is a nonempty finite subsemigroup of $\Perm(X_{k+1})$,
containing the identity induced by $e_{k+1}$,
and hence a subgroup.

Since these constructions depend only on the action of $G_k$
on $X_k$, we may equally use its induced permutation group
$\rho_{e_k}(G_k)$ in place of $G_k$.
More generally, for images of idempotents $U\supsetneq V$
and $G\leq\Perm(U)$, we write $P_{U\supsetneq V}(G)$
for the group given by the same construction.

For the step $G_k\to G_{k+1}$ put
\[
 P_{k+1}=\rho_{e_{k+1}}^{-1}
 \bigl(P_{X_k\supsetneq X_{k+1}}(G_k)\bigr).
\]
Thus $P_{k+1}$ and $G_{k+1}$ are subgroups of $H(e_{k+1})$,
and the element of $P_{k+1}$ inducing $w|_{X_{k+1}}$
is $e_{k+1}we_{k+1}$ (Lemma~\ref{lem:local}).

Following Rhodes~\cite[\S4.11]{WildBook}, the step from $G_k$ to
$G_{k+1}$ is an \emph{essential dependency} if
\[
 G_{k+1}\leq P_{k+1}.
\]

\begin{definition}[Critical dependency]\label{def:critical}
The step from $G_k$ to $G_{k+1}$, for $1\le k<m$, is a
\emph{critical dependency} if the subgroup
\[
 K_{k+1}=P_{k+1}\cap G_{k+1}
\]
has normal closure $G_{k+1}$, that is,
\begin{equation}\label{eq:critical}
 \boxed{\ \langle K_{k+1}^{G_{k+1}}\rangle=G_{k+1}.\ }
\end{equation}
\end{definition}
A chain of nontrivial subgroups satisfying~\eqref{eq:chain} is called an
\emph{essential-dependency chain} (respectively, a
\emph{critical-dependency chain}) if every successive step is an
essential dependency (respectively, a critical dependency).
The length of either chain is the number $m$ of its subgroup levels,
not the number $m-1$ of dependency steps.
Rhodes' essential-dependency condition
$G_{k+1}\le P_{k+1}$ implies $K_{k+1}=G_{k+1}$
and hence implies critical dependency. The two group-theoretic
conditions are not equivalent: for instance, the proper subgroup of $S_3$
generated by a transposition has normal closure $S_3$. The construction in
Section~\ref{app:strict} exhibits actual critical dependencies that are not
essential.  Theorem~\ref{thm:separation} below shows that the difference between the two lower bounds can be arbitrarily large, even when each is computed using a longest chain of the corresponding type.

A finite semigroup $T$ is \emph{absolute Type I} if and only if it
is generated by a (not necessarily strict) $\LL$-chain of its elements,
that is,
\[
 T=\langle t_1,\ldots,t_N\rangle,\qquad
 t_1\ge_{\LL}t_2\ge_{\LL}\cdots\ge_{\LL}t_N,
\]
where the $\LL$-preorder is computed within $T$ itself
(Rhodes--Steinberg~\cite[Theorems~4.12.14 and~4.12.19]{RS2009}).

For a finite semigroup $T$, its \emph{Type II subsemigroup} $T^{\II}$
is characterized by the Type II Theorem (Ash, Ribes--Zalessky;
Rhodes--Steinberg~\cite[Theorem~4.17.30]{RS2009})
as the smallest subsemigroup of $T$ containing $\E(T)$ and
closed under weak conjugation. That is, whenever $u\in T^{\II}$
and $s,t\in T$ satisfy $sts=s$, we have $sut,tus\in T^{\II}$.
These closure properties are given by Rhodes--Steinberg
\cite[Proposition~4.12.4]{RS2009}; see also the original
Rhodes--Tilson paper~\cite{RT1972}.

\begin{theorem}[Main Theorem]\label{thm:main}
If $S$ admits a critical-dependency chain of $m$ nontrivial subgroups, then
\[
 \cpx(S)\ge m.
\]
\end{theorem}

\section{Sandwiching and faithful subgroup actions}
\begin{lemma}[Sandwiching]\label{lem:sandwich}
If $e,f\in\E(S)$ and $Z=Xe \supseteq Xf$, then $f'=efe$ is an
idempotent with
\[
 f'\le e,\qquad Xf'=Xf,\qquad f'|_Z=f|_Z.
\]
Moreover, for $f_1,\ldots,f_\ell\in\E(S)$ with
$Xf_j\subseteq Z$ for every $j$, let $f'_j=ef_je$.  Then
\begin{equation}\label{eq:sandwich-product}
 x f_1f_2\cdots f_\ell
 =x f'_1f'_2\cdots f'_\ell \qquad (x\in Z).
\end{equation}
\end{lemma}
\begin{proof}
Since $e$ fixes $Xe$ pointwise, it fixes $Xf$ pointwise, so $fe=f$.  Thus $f'=e(fe)=ef$, whence $(f')^2=efef=ef^2=ef=f'$. It is immediate that $ef'=f'=f'e$.  
This proves that $f'$ is an idempotent below $e$. 
For $x\in Xe$, one has $xf'=x(efe)=(xe)fe=xfe=xf$, so $f'$ and $f$ restrict to the same map on $Xe$. 
For $x\in X$, $xf'=xefe=xef\in Xf$, so $Xf' \subseteq Xf$. Conversely,  $xf = xff=x(fe)f=xf(ef)=xff' \in Xf'$,  showing $Xf \subseteq Xf'$.

Next fix $x\in Z=Xe$ and prove~\eqref{eq:sandwich-product}
by induction on the number of factors $\ell$.  For one factor,
$xf_1=xf'_1$.  For $1\leq j<\ell$, assume the induction hypothesis that
$xf_1\cdots f_j=xf'_1\cdots f'_j=y$, then $y\in Z$, since
every $f_j$ and $f'_j$ maps $Z$ into $Z$.  Consequently
$yf_{j+1}=yf'_{j+1}$, completing the induction up to $\ell$.
\end{proof}

\begin{lemma}[Faithful subgroup action]\label{lem:local}
Let $e\in\E(S)$ and $Z=Xe$.  If $s\in S$ induces a permutation
$s|_Z$ of $Z$, then $ese\in H(e)$ and
$(ese)|_Z=s|_Z$.  The restriction homomorphism
$\rho_e:H(e)\to\Perm(Z)$, $h\mapsto h|_Z$,
is an isomorphism; in particular $ese$ is the unique element of $H(e)$ inducing
$s|_Z$.
\end{lemma}
\begin{proof}
The transformation $ese$ maps $X$ into $Z$ and acts on $Z$ as $s$. Indeed,  for any $z\in Z=Xe$, we have
\begin{eqnarray*}
   zese &=& zse  \mbox{\ \ \ \  since }ze=z\\
         &=& zs \mbox{\ \ \ \ since $s$ permutes $Z=Xe$, which is fixed pointwise by $e$.}
\end{eqnarray*}
Also, $ese\in eSe$, so $e$ is a two-sided identity for $ese$.

Since $Z$ is finite, we may choose  $w>1$ so that $(s|_Z)^w$ is the identity permutation on $Z$.
Take an arbitrary $x\in X$. Now,
\[
x\cdot(ese)^{w}
=(x\cdot e)\cdot(ese)^{w}
=x\cdot e.
\]
 Since $(X,S)$ is faithful, this proves
\[
e=(ese)^{w}.
\]
It follows that  $(ese)^{w-1}(ese)=e=(ese)(ese)^{w-1}$, hence  $(ese)^{w-1}$ is the inverse to $ese$ for identity $e$. In particular, $ese\in H(e)$.

If $h,h'\in H(e)$ agree on $Z$, then for $x\in X$, 
$xh=(xe)h=(xe)h'=xh'$, so $\rho_e$ is injective; it is onto $\Perm(Z)$ by the first part.
Compare Egri-Nagy--Nehaniv~\cite[Appendix, Theorem~5]{SkeletonKey}.
\end{proof}

\section{Construction of absolute Type I semigroups}
For $1\le k\le m$, define $E_k$ to be the set of idempotents with image $X_k$.
\[
 E_k=\{e\in \E(S) :Xe=X_k\},
\]
Also for $1\le i\le m$, define
\begin{equation}\label{eq:Ti}
 \boxed{\ T_i=\langle G_i,\ldots,G_m,E_{i+1},\ldots,E_m\rangle.\ }
\end{equation}
Thus, inside $S$, we have a subsemigroup chain $T_1\supseteq\cdots\supseteq T_m$ with $T_m=G_m$.

\begin{lemma}[Conjugate translators]\label{lem:trans}
For $1\le j \le k<m$ and $f\in\mathcal I_{k+1}$, the
sandwiched idempotent $f'=e_kfe_k$ belongs to $\E(T_j)$.
\end{lemma}
\begin{proof}
Choose $g\in G_k$ with $Xf=X_{k+1}g$.  By
Lemma~\ref{lem:sandwich}, $f'\le e_k$ and $Xf'=X_{k+1}g$.
Let
\[
 \alpha=gf'g^{\omega-1}.
\]
The identities $g^{\omega-1}g=gg^{\omega-1}=e_k$ and
$f'\le e_k$ show that $\alpha$ is idempotent. Indeed, 
\[
 \alpha^2 =  gf'g^{\omega-1} gf'g^{\omega-1} = gf'e_k f'g^{\omega-1}= gf' f'g^{\omega-1}= gf' g^{\omega-1}= \alpha. \]
 
 Moreover, \begin{eqnarray*}
X\alpha & = &  X gf' g^{\omega-1}\\
                &=  & X (e_k g) f' g^{\omega-1} \mbox { \  \  \  since  $e_k$ is the identity for $G_k$}\\
                 &=  & (X e_k)  g f' g^{\omega-1}\\
                 & = & X_k g f'  g^{\omega-1} \mbox{  \  \  \ since $X_k$ is the image of $e_k$}\\
                  & = & X_k  f'  g^{\omega-1} \mbox{  \  \  \ since $g$ permutes $X_k$}\\
                  & = & X e_k f' g^{\omega-1} \mbox{  \  \  \ since $X_k$ is the image of $e_k$}\\
                  & = & X f' g^{\omega-1} \mbox{  \  \  \ since $f' \leq e_k$}\\
                  &= & X_{k+1}g g^{\omega-1}  \mbox{  \  \  \ since $Xf'=X_{k+1}g$}\\
                  &= &  X_{k+1} e_k  \mbox{  \  \  \ since $g g^{\omega-1}=e_k$}\\
                  &=&   X_{k+1} \mbox{\ \ \ \  since $X_{k+1}\subseteq X_k=Xe_k$ and $e_k$ fixes every element of $X_k$ pointwise.}
                  \end{eqnarray*}
This proves that $\alpha\in E_{k+1}$.\\
Since $f'=g^{\omega-1}\alpha g$ and $G_k\cup E_{k+1}\subseteq T_k$, 
we obtain $f'\in\E(T_j)$ as $j\leq k$.
\end{proof}

\begin{proposition}[Absolute Type I]\label{prop:typeI}
Each $T_i$ is a non-aperiodic absolute Type I semigroup.
\end{proposition}
\begin{proof}
Fix $1\leq i\leq m$ and denote $T_i$ by $T$.  For each $k$ with $m \geq k \geq i$, every $g\in G_k$
is $\LL_T$-equivalent to $e_k$, since
$ge_k=g$ and $g^{\omega-1}g=e_k$, with both multipliers in $T$.
For $k>i$ and $f\in E_k$, $f$ and $e_k$ are idempotents with the
same image $X_k$; hence $fe_k=f$ and $e_kf=e_k$.
These are equations in $T$, so $f\mathrel{\LL_T}e_k$.
Thus every generator belongs to one of the $\LL_T$-classes of
$e_i,\ldots,e_m$.

For $i\le k<m$, since $e_{k+1}e_k=e_{k+1}$,
$T^1e_{k+1}\subseteq T^1e_k$.  Equality would give
$e_k=te_{k+1}$ for some $t\in T^1$, implying
$X_k\subseteq X_{k+1}$, contrary to~\eqref{eq:chain}.
Consequently these classes form a strictly descending chain
\[
 L_T(e_i)>_{\LL}L_T(e_{i+1})>_{\LL}\cdots>_{\LL}L_T(e_m).
\]
In particular, we may enumerate \emph{all} the elements of the finite
generating set $G_i\cup\cdots\cup G_m\cup E_{i+1}\cup\cdots\cup E_m$
as $t_1,\ldots,t_N$, as a non-strict descending $\LL_T$-class chain.
Then
\[
 T=\langle t_1,\ldots,t_N\rangle,\qquad
 t_1\ge_{\LL_T}t_2\ge_{\LL_T}\cdots\ge_{\LL_T}t_N.
\]
Thus $T$ is absolute Type I, and it is non-aperiodic since it
contains the nontrivial subgroup $G_i$.
\end{proof}

\section{Critical dependencies and Type II}
\begin{lemma}[Normal intersections with Type II]\label{lem:normal}
For any subgroup $G\le T$, the intersection $T^{\II}\cap G$ is a
normal subgroup of $G$.  Thus if $K\le G$ and $K\subseteq T^{\II}$,
then $\langle K^G\rangle\subseteq T^{\II}\cap G$.
\end{lemma}
\begin{proof}
The intersection contains the identity $e_G$, which is an
idempotent.  It is closed under products and under taking inverses,
since the inverse of $x\in G$ is a positive power $x^{\omega-1}$.
Hence it is a subgroup of $G$.
For $x\in T^{\II}\cap G$ and $g\in G$, let
$s=g^{\omega-1}$ and $t=g$.  Then $sts=s$.
By \emph{weak-conjugation closure of the Type II subsemigroup}
\cite[Proposition~4.12.4]{RS2009},
$g^{\omega-1}xg\in T^{\II}$.  It also belongs to $G$.
Thus $T^{\II}\cap G\trianglelefteq G$, and contains
$\langle K^G\rangle$ whenever it contains $K$.
\end{proof}

\begin{lemma}[Realization of translator permutations]\label{lem:realize}
For $1\le j \le k<m$, the group $P_{k+1}\le H(e_{k+1})$ is contained in
$\langle\E(T_j)\rangle\subseteq T_j^{\II}$.
\end{lemma}
\begin{proof}
Let $h\in P_{k+1}$.  By definition, choose
$f_1,\ldots,f_\ell\in\mathcal I_{k+1}$ such that the product
$w=f_1f_2\cdots f_\ell\in S$ induces on $X_{k+1}$ the same
permutation as $h$.  Put $f'_i =e_kf_i e_k$ for
$1\le i \le\ell$.  By Lemma~\ref{lem:trans},
$f'_1,\ldots,f'_\ell\in\E(T_j)$.
Every $f_i$ maps $X_k$ into itself, and
$X_{k+1}\subseteq X_k$.  The product identity
\eqref{eq:sandwich-product}, applied with $e=e_k$,
gives explicitly
\begin{equation}\label{eq:translator-product}
 xf_1f_2\cdots f_\ell
 =xf'_1f'_2\cdots f'_\ell
 \qquad\text{for every }x\in X_{k+1}.
\end{equation}
Since both products induce the same permutation
of $X_{k+1}$ as $h$, Lemma~\ref{lem:local}, applied with
$e=e_{k+1}$, gives
\begin{equation}\label{eq:realization-product}
 \boxed{\displaystyle
 h=e_{k+1}f_1f_2\cdots f_\ell e_{k+1}
   =e_{k+1}f'_1f'_2\cdots f'_\ell e_{k+1}.}
\end{equation}
These are equalities of \emph{elements of $S$}, not merely of
restrictions to $X_{k+1}$: both sandwiched products belong to
$H(e_{k+1})$, and faithfulness of its action on $X_{k+1}$
identifies each with $h$.
Finally, for fixed $j \leq k$ both $e_{k+1}$  and all $f'_1, \dots, f'_
\ell$ belong to $\E(T_j)$, so \eqref{eq:realization-product} exhibits $h$ as
a product of $\ell+2$ idempotents of $T_j$.  In particular,
$h\in\langle\E(T_j)\rangle\subseteq T_j^{\II}$.
\end{proof}

\begin{proof}[Proof of the Main Theorem]
Consider the semigroups $T_1,\ldots,T_m$
defined in~\eqref{eq:Ti}.They are non-aperiodic absolute Type I semigroups by
Proposition~\ref{prop:typeI}.  Fix $1\le j<m$.
For every $k$ with $j\le k<m$, Lemma~\ref{lem:realize} gives
$K_{k+1}=P_{k+1}\cap G_{k+1}\subseteq T_j^{\II}$.
By Lemma~\ref{lem:normal}, $T_j^{\II}\cap G_{k+1}$
is normal in $G_{k+1}$.  Since the step from $G_k$ to
$G_{k+1}$ is critical,
\[
 G_{k+1}=\langle K_{k+1}^{G_{k+1}}\rangle\subseteq T_j^{\II}.
\]
Each $E_k$ with $k\ge j+2$ is already a subset of
$\E(T_j)\subseteq T_j^{\II}$.  Hence every generator of
$T_{j+1}$ belongs to $T_j^{\II}$, and therefore
\begin{equation}\label{eq:alternating}
 S\supseteq T_1\supseteq T_1^{\II}\supseteq T_2
 \supseteq T_2^{\II}\supseteq\cdots\supseteq T_m\supseteq T_m^{\II}.
\end{equation}
The Type I/Type II alternating-chain lower bound of
Rhodes--Tilson~\cite{RT1972} (see
Rhodes--Steinberg~\cite[Theorem~4.12.17]{RS2009})
states that a chain of the form~\eqref{eq:alternating} with each $T_j$
non-aperiodic and absolute Type I implies $\cpx(S)\geq m$. Both
conditions hold for each of our $T_j$, and hence $\cpx(S)\ge m$.
\end{proof}

\begin{corollary}[Essential Dependencies Lower Bound (Rhodes)]
\label{cor:rhodes}
If $S$ admits an essential-dependency chain of $m$ nontrivial subgroups,
then $\cpx(S)\ge m$.  This is Rhodes' essential-dependency lower bound
\cite[Theorem~4.11a, p.~50]{WildBook}.
\end{corollary}
\begin{proof}
For each $1\le k<m$, $K_{k+1}=G_{k+1}$, so every step is critical.
Apply the Main Theorem.
\end{proof}

\begin{remark}[Simple groups]\label{rem:simple}
If $G_{k+1}$ is a nontrivial simple group, it suffices that
$K_{k+1}=P_{k+1}\cap G_{k+1}$ be nontrivial, since then
$\langle K_{k+1}^{G_{k+1}}\rangle=G_{k+1}$.
\end{remark}

For any subgroup $G$ with identity $e$, define its \emph{support}
on $Xe$ to be the set of points actually moved by some element of $G$:
\[
 \operatorname{supp}(G)=\{x\in Xe:xg\ne x\text{ for some }g\in G\}.
\]

\begin{proposition}[Support decreases under essential dependency]
\label{prop:support}
For any essential-dependency step $G_k\to G_{k+1}$ in a chain
as in~\eqref{eq:chain},
\[
 \operatorname{supp}(G_{k+1})
 \subseteq X_{k+1}\cap\operatorname{supp}(G_k)
 \subsetneq\operatorname{supp}(G_k).
\]
Consequently, any chain of $m$ nontrivial subgroup levels linked by
essential dependencies satisfies $m\leq |\operatorname{supp}(G_1)|-1$.
\end{proposition}
\begin{proof}
Each point of $X_{k+1}\setminus\operatorname{supp}(G_k)$ belongs to
every image in $\mathcal O_{k+1}$, so it is fixed by every idempotent
translator and hence by $G_{k+1}$, since
$G_{k+1}\leq P_{k+1}$. Moreover, $X_{k+1}$ cannot contain
$\operatorname{supp}(G_k)$: otherwise $X_{k+1}$ would be invariant
under $G_k$, so every translator would have image $X_{k+1}$ and fix
it pointwise, making $P_{k+1}$ trivial and contradicting the essential
dependency to the nontrivial group $G_{k+1}$. This proves the strict
support inclusion. Since each nontrivial subgroup acts faithfully on
its image (Lemma~\ref{lem:local}), it has support of cardinality at least
two. The support cardinality decreases at least once at each of the
$m-1$ steps, so $|\operatorname{supp}(G_1)|\geq m+1$.
\end{proof}

\begin{proposition}[Supports under critical dependencies]\label{prop:critical-support}
For every critical-dependency step $G_k\to G_{k+1}$ between
nontrivial subgroups in a chain as in~\eqref{eq:chain},
\[
 \varnothing\ne\operatorname{supp}(K_{k+1})
 \subseteq \operatorname{supp}(P_{k+1})
 \subseteq X_{k+1}\cap\operatorname{supp}(G_k)
 \subsetneq\operatorname{supp}(G_k).
\]
Nevertheless, $\operatorname{supp}(G_{k+1})$ need not be contained in
$\operatorname{supp}(G_k)$, nor need its cardinality decrease.
\end{proposition}
\begin{proof}
The first inclusion follows since $K_{k+1}\leq P_{k+1}$
acts faithfully on $X_{k+1}$ and is nontrivial, since otherwise its
normal closure could not be the nontrivial group $G_{k+1}$.
As in Proposition~\ref{prop:support}, every point of
$X_{k+1}\setminus\operatorname{supp}(G_k)$ lies in every image in
$\mathcal O_{k+1}$ and is fixed by every translator, hence by
$P_{k+1}$ on $X_{k+1}$. If $X_{k+1}$ contained the whole
support of $G_k$, its orbit would be a singleton and the translator
permutation group would be trivial, a contradiction.
The last assertion is witnessed by the consecutive rank-$r$ and
rank-$(r-1)$ groups ($r\geq4$) in the construction of
Theorem~\ref{thm:separation} below: each has support of cardinality
three, and the lower group moves a point fixed by the upper group.
\end{proof}

The lower support can even have strictly greater cardinality than the
upper support. For example, in $S=\mathcal T_{\{1,2,3,4,5\}}$ take
$G_k=\operatorname{Sym}(\{1,2,3\})$ acting on $X_k=X$ and fixing
$4,5$, and $X_{k+1}=\{1,2,4,5\}$. Take $e_{k+1}$ to fix this
image pointwise and map $3$ to $1$, and let $G_{k+1}=H(e_{k+1})$.
The three idempotents sending $1$ to $3$, $2$ to $1$, and $3$ to $2$,
respectively, and fixing all other points, are idempotent translators.
Their product $p$ induces $(1\ 2)$ on $X_{k+1}$ and satisfies
$p^2=e_{k+1}$ and $p^3=p$, so $p\in P_{k+1}\leq G_{k+1}$.
Since $G_{k+1}$ acts faithfully as
$\operatorname{Sym}(X_{k+1})\cong S_4$, the conjugates of $p$ in
$G_{k+1}$ generate the whole of $G_{k+1}$. Hence the normal closure
of $P_{k+1}$ in $G_{k+1}$ is $G_{k+1}$.
This critical dependency has support sizes three and four, respectively.

The distinction is between the support of the translator-induced
permutations and that of their normal closure in the selected lower
group. More precisely, for subgroups $K\leq G$ acting on a common
image, we have
\[
 \operatorname{supp}(\langle K^G\rangle)
 =\bigcup_{g\in G}\operatorname{supp}(K)g,
\]
since conjugation transports support and a point fixed by every generator
is fixed by the generated group. In a critical dependency this union is the support of
$G_{k+1}$. Thus a point of $X_{k+1}$ fixed by all translators may be
moved by their conjugates in $G_{k+1}$.
In either kind of dependency, at least one point of the upper support
is absent from the lower image. Essential dependency entails that the
support of the lower group is a proper subset of the support of the upper
group. Critical dependency does not entail this, since taking normal closure
in the lower group may introduce additional points into the support. This concerns supports of permutation actions, not
the orders of the groups: a decrease in support does not in general
imply a decrease in group order.

\providecommand{\Sym}{\operatorname{Sym}}
\section{The Burning Tower of Triangles: An Unbounded Gap between the Lower Bounds}
\label{app:strict}

\begin{theorem}[Unbounded separation]\label{thm:separation}
For every $n\geq3$, there exists an $n$-state transformation monoid
$\mathcal B_n$ of complexity $n-1$ for which the maximum lengths of
critical-dependency chains and essential-dependency chains are $n-1$ and $2$,
respectively. In particular,
the critical-dependency lower bound is exact for this family, and the
difference between the two lower bounds is unbounded.
\end{theorem}
\begin{proof}
 We give an explicit construction and establish both maximal chain lengths.

\paragraph{The burning tower of triangles monoid.}
The intuition behind the following construction is that of a tower of
overlapping triangles, with only the uppermost triangle active, admitting
the full symmetry group $S_3$, while the vertices below it remain fixed.
As the tower burns down along the chain constructed below, the uppermost
vertex is lost from the image, and a previously fixed vertex is recruited
to form a new active triangle with the two surviving vertices.
At rank three only a single triangle remains, and at rank two it is
reduced to an edge. Thus the system repeatedly loses distinguishability
of states while renewing its capacity for reversible behaviour on a
different set of states.
What decreases is the number of distinct occupied locations, not the
number of available locations. If an initial token is placed at each
point of $X$, the occupied locations after a transformation $t$ are
$Xt$. Subsequent composition cannot increase their number or separate
tokens that have coalesced, since $xt=yt$ implies $xts=yts$. A location
absent from the distinguished image may nevertheless be used temporarily
by translator words of the same rank. At rank $r$, the points in the set $F_r$ defined below are frozen,
not burnt.
We formalize this intuition in a family of transformation monoids
$\mathcal B_n$, which we call the \emph{burning tower of triangles monoids}.
Let $X=\{1,\ldots,n\}$. Define $F_r$ for $1\leq r\leq n$, with $F_r=\varnothing$ for $r\leq3$  and
\[
 F_r=\{1,\ldots,r-3\}, \quad \text{for} \,\,\, 4 \leq r \leq n,
\]
and define
\[
 \mathcal B_n=\{t\in\mathcal T_X: xt=x\text{ for all }x\in F_{|Xt|}\}.
\]
\begin{figure}[t]
\centering
\resizebox{\linewidth}{!}{%
\begin{tikzpicture}[
  x=.84cm,y=.88cm,font=\small,
  fixed/.style={circle,draw=black!70,fill=black!15,minimum size=7.2mm,inner sep=0pt,font=\scriptsize},
  moving/.style={circle,draw=blue!65!black,fill=blue!8,minimum size=7.2mm,inner sep=0pt,thick,font=\scriptsize},
  idemstate/.style={circle,draw=black!70,minimum size=7.2mm,inner sep=0pt,font=\scriptsize},
  dep/.style={-{Stealth[length=2mm]},thick},
  note/.style={font=\scriptsize,align=left,anchor=west},
  head/.style={font=\small\bfseries}
]
\def\groupcol{14.5}
\def\edgecol{15.2}
\node[head,anchor=east] at (-.65,.85) {Rank};
\node[head] at (6.5,.85) {Image $X_r=\{1,\ldots,r\}$};
\node[head] at (\groupcol,.85) {Group};
\node[head,anchor=west] at (\edgecol,.85) {Dependency};

\node[anchor=east] at (-.65,0) {$n$};
\foreach \x/\lab in {0/1,1/2,2/3,4/{r-3},5/{r-2},6/{r-1},7/r,8/{r+1},10/{n-3}}
  \node[fixed] at (\x,0) {$\lab$};
\foreach \x in {3,9} \node at (\x,0) {$\cdots$};
\foreach \x/\lab in {11/{n-2},12/{n-1},13/n}
  \node[moving] at (\x,0) {$\lab$};
\node (Gn) at (\groupcol,0) {$S_3$};

\node[anchor=east] at (-.65,-1.3) {$n-1$};
\foreach \x/\lab in {0/1,1/2,2/3,4/{r-3},5/{r-2},6/{r-1},7/r,8/{r+1}}
  \node[fixed] at (\x,-1.3) {$\lab$};
\foreach \x in {3,9} \node at (\x,-1.3) {$\cdots$};
\foreach \x/\lab in {10/{n-3},11/{n-2},12/{n-1}}
  \node[moving] at (\x,-1.3) {$\lab$};
\node (Gnm1) at (\groupcol,-1.3) {$S_3$};
\draw[dep,blue!65!black] (Gn.south) -- (Gnm1.north);
\node[note] at (\edgecol,-.65) {critical only\\$P_{n-1}=\langle(n-2\ \ n-1)\rangle$};

\begin{scope}[yshift=-1.144cm]
\foreach \x in {-.85,0,7,14.5} \node at (\x,-1.1) {$\vdots$};

\node[anchor=east] at (-.65,-2.2) {$r+1$};
\foreach \x/\lab in {0/1,1/2,2/3,4/{r-3},5/{r-2}}
  \node[fixed] at (\x,-2.2) {$\lab$};
\node at (3,-2.2) {$\cdots$};
\foreach \x/\lab in {6/{r-1},7/r,8/{r+1}}
  \node[moving] at (\x,-2.2) {$\lab$};
\node (Gp1) at (\groupcol,-2.2) {$S_3$};

\node[anchor=east] at (-.65,-3.5) {$r$};
\foreach \x/\lab in {0/1,1/2,2/3,4/{r-3}}
  \node[fixed] at (\x,-3.5) {$\lab$};
\node at (3,-3.5) {$\cdots$};
\foreach \x/\lab in {5/{r-2},6/{r-1},7/r}
  \node[moving] at (\x,-3.5) {$\lab$};
\node (Gr) at (\groupcol,-3.5) {$S_3$};

\node[anchor=east] at (-.65,-4.8) {$r-1$};
\foreach \x/\lab in {0/1,1/2,2/3}
  \node[fixed] at (\x,-4.8) {$\lab$};
\node at (3,-4.8) {$\cdots$};
\foreach \x/\lab in {4/{r-3},5/{r-2},6/{r-1}}
  \node[moving] at (\x,-4.8) {$\lab$};
\node (Gm1) at (\groupcol,-4.8) {$S_3$};

\foreach \x in {-.85,0,4,14.5} \node at (\x,-5.9) {$\vdots$};

\node[anchor=east] at (-.65,-7) {$3$};
\foreach \x/\lab in {0/1,1/2,2/3} \node[moving] at (\x,-7) {$\lab$};
\node (G3) at (\groupcol,-7) {$S_3$};
\node[anchor=east] at (-.65,-8.3) {$2$};
\foreach \x/\lab in {0/1,1/2} \node[moving] at (\x,-8.3) {$\lab$};
\node (G2) at (\groupcol,-8.3) {$C_2$};

\draw[dep,blue!65!black] (Gp1.south) -- (Gr.north);
\node[note] at (\edgecol,-2.85) {critical only\\$P_r=\langle(r-1\ \ r)\rangle$};
\draw[dep,blue!65!black] (Gr.south) -- (Gm1.north);
\node[note] at (\edgecol,-4.15) {critical only\\$P_{r-1}=\langle(r-2\ \ r-1)\rangle$};
\draw[dep] (G3.south) -- (G2.north);
\node[note] at (\edgecol,-7.65) {essential\\$P_2=\langle(1\ \ 2)\rangle$};

\node[fixed] at (0,-9.8) {};
\node[note] at (.55,-9.8) {fixed by the group}; 
\node[moving] at (7,-9.8) {};
\node[note] at (7.55,-9.8) {moved by the group};

\end{scope}
\end{tikzpicture}%
}
\caption{The critical-dependency chain in $\mathcal B_n$, with rank-indexed
images $X_r=\{1,\ldots,r\}$. The group column shows the induced actions of $G_r$ up to isomorphism; the arrow labels give the induced permutation groups of $P_{r-1}$ for the respective steps.
The symbolic columns are shown for separated indices; for smaller $n$ or $r$,
coincident indices and empty gaps are suppressed. Each state retains its column.
At each step down from rank $r\geq4$, state $r$ leaves the distinguished image (the location is not destroyed) and the formerly fixed
state $r-3$ enters the support: $F_{r-1}=F_r\setminus\{r-3\}$, while the
support shifts left and retains cardinality three. The step from rank $3$ to
rank $2$ is essential; rank $1$ is not part of the dependency chain.}
\label{fig:mn-critical-chain-aligned}
\end{figure}
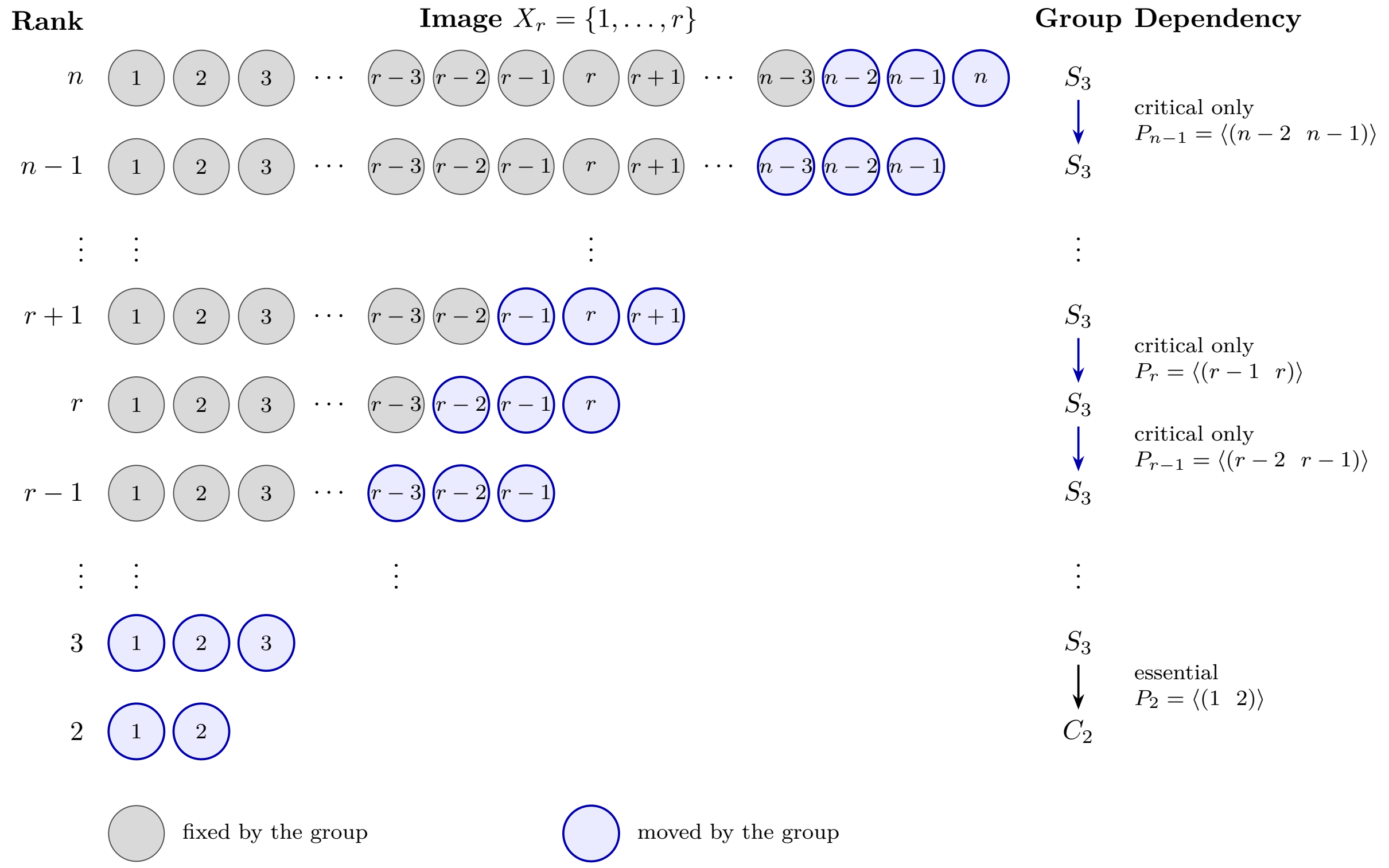

This is a monoid: it contains the identity, and if $s,t\in \mathcal B_n$,
then $|Xst|\leq\min(|Xs|,|Xt|)$, so both $s$ and $t$ fix
$F_{|Xst|}$ pointwise, and hence so does $st$.   Thus every transformation of rank $r$ in $\mathcal B_n$ fixes $F_r$ pointwise. 

In this section we index the groups, images and idempotents by rank,
so the chain runs in descending order of its indices.
For $2\leq r\leq n$, let $X_r=\{1,\ldots,r\}$ and define the
transformation $e_r$ of $X$ by
\[
 xe_r=\begin{cases}x,& x\leq r,\\ 1,& x>r.\end{cases}
\]
It is an idempotent of rank $r$ in $\mathcal B_n$, since it fixes
$X_r$ pointwise, and $F_r\subseteq X_r$. Put $G_r=H(e_r)$ in $\mathcal B_n$.
The chain satisfies
\[
 e_n>e_{n-1}>\cdots>e_2,\qquad
 X=X_n\supsetneq X_{n-1}\supsetneq\cdots\supsetneq X_2=\{1,2\}.
\]
Let $e$ be any idempotent of $\mathcal B_n$, with image $Y=Xe$ of
cardinality $r$. Every element of $H(e)$ has rank $r$ and fixes
$F_r\subseteq Y$ pointwise. Conversely, each permutation $\pi \in \Sym(Y)$ of $Y$ that
fixes $F_r$ pointwise extends to the transformation
$x\mapsto(xe)\pi$ in $\mathcal B_n$, with inverse in $e\mathcal B_n e$ given by
$x\mapsto(xe)\pi^{-1}$. By Lemma~\ref{lem:local}, restriction gives
an isomorphism
\[
 H(e)\cong\Sym(Y\setminus F_r)\cong
 \begin{cases}
 S_3,&r\geq3,\\
 C_2,&r=2,\\
 1,&r=1.
 \end{cases}
\]
In particular, this describes $G_r=H(e_r)$ with $Y=X_r$.

Since every subgroup of $\mathcal B_n$ is contained in a maximal subgroup
as described above, its support has cardinality at most three.
Moreover, a nontrivial subgroup moves at least two points, since
its action on its image is faithful (Lemma~\ref{lem:local}). Thus
for every nontrivial subgroup $G$ of $\mathcal B_n$,
\[
 2\leq |\operatorname{supp}(G)|\leq3.
\]

\paragraph{A chain of $n-1$ subgroup levels with critical dependencies.}
Fix $3\leq r\leq n$. For the step $G_r\to G_{r-1}$, we use the same translator and intersection notation as in Section~1, with lower index $r-1$. Put $a=r-2$, $b=r-1$
and $c=r$. The group $G_r$ acts as the full symmetric group on
$\{a,b,c\}$, fixing $F_r$ pointwise. The orbit of
$X_{r-1}=X_r\setminus\{c\}$ is therefore
\[
 \mathcal O_{r-1}=\{X_r\setminus\{a\},\ X_r\setminus\{b\},\
 X_r\setminus\{c\}\}.
\]
Each idempotent translator fixes $F_r$ pointwise since its image
contains $F_r$. As $X_{r-1}=F_r\cup\{a,b\}$, it follows that
$\rho_{e_{r-1}}(P_{r-1})\leq\langle(a\ b)\rangle$.

For distinct $u,v\in\{a,b,c\}$, let $f_{u,v}$ be the transformation
of $X$ obtained by first applying $e_r$ and then mapping $u$ to $v$,
fixing all other points of $X_r$. This is an idempotent of rank $r-1$
fixing $F_r$ pointwise, and so belongs to $\mathcal B_n$ since
$F_{r-1}\subseteq F_r$. Moreover,
\[
 Xf_{u,v}=X_rf_{u,v}=X_r\setminus\{u\}\in\mathcal O_{r-1},
\]
so it is an idempotent translator for this step. The word
$f_{a,c}f_{b,a}f_{c,b}$ induces the transposition $(a\ b)$ on
$X_{r-1}$, as shown in Figure~\ref{fig:mn-translators},
and fixes all other points of $X_{r-1}$. Thus
$\rho_{e_{r-1}}(P_{r-1})=\langle(a\ b)\rangle$.
Since $G_{r-1}=H(e_{r-1})$, we have $K_{r-1}=P_{r-1}$.
For $r\geq4$, this subgroup has order two and its normal closure in
$G_{r-1}\cong S_3$ is the whole group, since the conjugates of a transposition in $S_3$ are all the
transpositions, and these generate $S_3$. Thus the step is critical but not essential.
For $r=3$, $P_{r-1}=G_{r-1}\cong C_2$, so the step
is essential and hence critical.

For $r\geq4$, choosing $P_{r-1}$, the order-two
subgroup of $G_{r-1}$ inducing $\langle(a\ b)\rangle$ on $X_{r-1}$,
as the lower group makes the step essential. Its support has cardinality
two, so it cannot continue to another nontrivial essential level by
Proposition~\ref{prop:support}.
Critical dependency, in contrast, allows a formerly fixed vertex
to enter the support of the lower group, which still has cardinality three.

\begin{figure}[t]
\centering
\begin{tikzpicture}[
  font=\scriptsize,
  pt/.style={circle,draw=blue!65!black,fill=blue!8,minimum size=6.6mm,inner sep=0pt,thick},
  dep/.style={-{Stealth[length=2mm]},thick},
  head/.style={font=\small\bfseries}
]
\node[head,anchor=west] at (-.5,1.45) {Idempotent translators for $r\to r-1$ ($r\geq3$)};
\foreach \j/\u/\v/\lab in {0/a/b/c, 1/c/b/a, 2/c/a/b, 3/b/a/c}{
  \node[pt] at ({3.7*\j},.42) {$\u$};
  \node[pt] at ({3.7*\j},-.42) {$\v$};
  \node at ({3.7*\j},-1.2) {$X_r\setminus\{\lab\}$};
}
\draw[dep] (.65,0) -- node[above,font=\scriptsize] {$f_{a,c}$} (3.05,0);
\draw[dep] (4.35,0) -- node[above,font=\scriptsize] {$f_{b,a}$} (6.75,0);
\draw[dep] (8.05,0) -- node[above,font=\scriptsize] {$f_{c,b}$} (10.45,0);
\end{tikzpicture}
\caption{Idempotent translators for the step from $G_r$ at
rank $r\geq3$ to $G_{r-1}$ at rank $r-1$.
Put $a=r-2$, $b=r-1$ and $c=r$, so that $\{a,b,c\}$ is the
support of $G_r$. Each column shows, from top to bottom, the images of the
points $a$ and $b$ of $X_{r-1}$ under the factors applied so far, and the
set beneath it is the corresponding image of $X_{r-1}$.
The word $f_{a,c}f_{b,a}f_{c,b}$ induces the
transposition $(a\ b)=(r-2\ \ r-1)$ on $X_{r-1}$ and fixes $F_r$
pointwise. Both transposed points belong to the support of the lower
group $G_{r-1}$, namely $\{r-3,r-2,r-1\}$ for $r\geq4$ and
$\{1,2\}$ for $r=3$.}
\label{fig:mn-translators}
\end{figure}
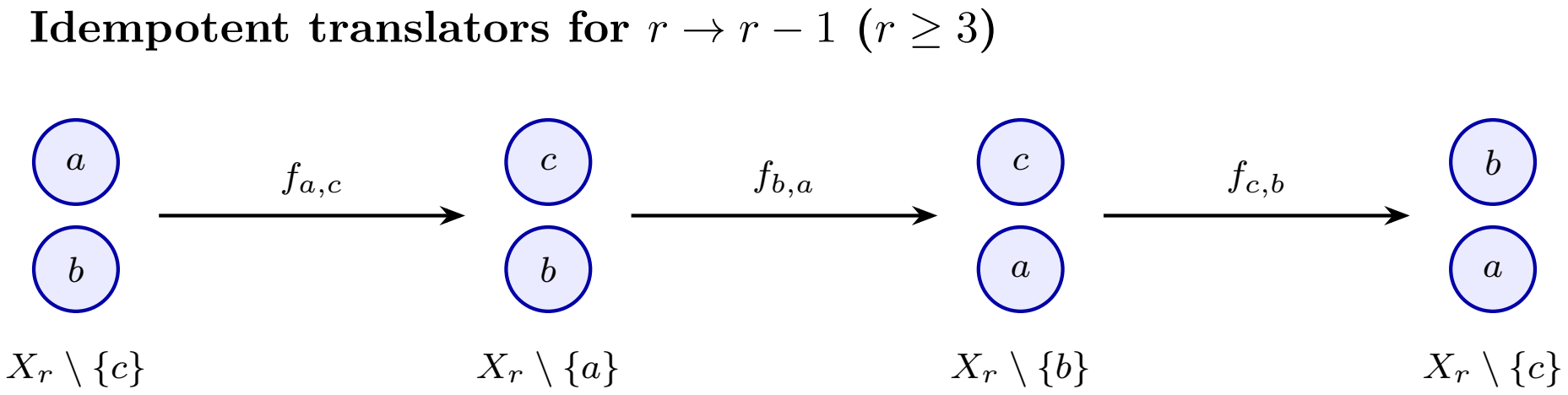

Consequently, all $n-2$ steps are critical dependencies, as shown in
Figure~\ref{fig:mn-critical-chain-aligned}, and
Theorem~\ref{thm:main} gives $\cpx(\mathcal B_n)\geq n-1$.
Since $\mathcal B_n\leq\mathcal T_X$ and $\cpx(\mathcal T_X)=n-1$
\cite{WildBook},
monotonicity of complexity under division gives
$\cpx(\mathcal B_n)=n-1$.
Alternatively, Rhodes' spectrum bound
\cite[Proposition~3.31, pp.~30--31]{WildBook} gives
$\cpx(\mathcal B_n)\leq |\operatorname{spectrum}(X,\mathcal B_n)|\leq n-1$,
where $\operatorname{spectrum}(X,\mathcal B_n)=\{|Xt|:t\in\mathcal B_n,\ |Xt|>1\}$.
Together with the lower bound this again gives equality. No chain of nontrivial subgroups satisfying~\eqref{eq:chain} can have
more than $n-1$ levels, since the image cardinalities strictly decrease and a
subgroup with a singleton image is trivial.

\paragraph{Every essential-dependency chain has at most two levels.}
Consider any essential-dependency chain in $\mathcal B_n$, not
necessarily a subchain of the particular critical-dependency chain
constructed above. Every nontrivial subgroup of $\mathcal B_n$ has support
of cardinality at most three. By Proposition~\ref{prop:support}, such a
chain therefore has at most $3-1=2$ levels.
This bound is attained by the last two groups of the constructed chain
(at ranks three and two). Thus both maxima in the theorem are attained,
and the difference of the lower bounds is $n-3$.
\end{proof}

The critical-dependency lower-bound theorem
(Theorem~\ref{thm:main}) provides a unified theoretical
justification for essential-dependency lower bounds
and establishes a stronger lower bound that can exceed
the essential-dependency lower bound by an arbitrarily
large amount (Theorem~\ref{thm:separation}).\footnote{{ \bf Computational remark.} The results proved here have practical consequences for efficient computer algebraic computation of lower bounds.
Rhodes' essential-dependency bound is implemented in the GAP package
SgpDec~\cite{SgpDec2014,SgpDec2025}; see also Gao~\cite{Gao2024}.
The critical-dependency test replaces the equality
$K_{k+1}=G_{k+1}$ of the essential-dependency
condition by the normal-closure condition
\eqref{eq:critical}. This modification was implemented in the GAP package
SgpDec on 28 November 2026 (commit
\href{https://github.com/gap-packages/sgpdec/commit/748e3e9179493671a5327e3c8180c578fc819c32}
{\texttt{748e3e9}}) and is available in the published
package beginning with version~1.3.0.
See the function
\href{https://github.com/gap-packages/sgpdec/blob/v1.3.1/lib/lowerbound.gi\#L57-L101}
{\texttt{CriticalDependencyGroup}}
in SgpDec version~\href{https://github.com/gap-packages/sgpdec/releases/tag/v1.3.1}
{1.3.1}.
Algorithms for computing the maximum
lengths of chains linked by essential or critical dependencies, together
with their computational implementation and experimental validation, are
the subject of a separate companion study. None of these computations is needed for
the proofs here.}

\paragraph{Acknowledgements.}
The authors gratefully acknowledge the support of the Natural Sciences and Engineering Research Council of Canada (NSERC), funding reference number RGPIN-2019-04669. 
Les auteurs
remercient le Conseil de recherches en sciences naturelles
et en g\'{e}nie du Canada (CRSNG) pour son soutien financier,
num\'{e}ro de r\'{e}f\'{e}rence RGPIN-2019-04669.

\paragraph{Tool Use.}
The paper was typeset in \LaTeX.
ChatGPT 6.2 Sol (OpenAI) was used to produce figures, proofread
and format the text, and generate code to assist in verifying
examples. The authors reviewed all AI-assisted material,
independently checked the examples, and take full responsibility
for the contents of this paper. The mathematical proofs do not
depend on computational verification.

\end{document}